\documentclass[a4paper,12pt]{amsart}
\usepackage{amssymb}
\usepackage{ifthen}
\usepackage{graphicx}
\usepackage{subcaption}
\usepackage{amsmath}  
\usepackage{amsthm}   
\usepackage{hyperref} 

\nonstopmode \numberwithin{equation}{section}
\theoremstyle{plain}
\newtheorem{manualtheoreminner}{Theorem}
\newenvironment{manualtheorem}[1]{%
  \renewcommand\themanualtheoreminner{#1}%
  \manualtheoreminner
}{\endmanualtheoreminner}
\newtheorem{thm}{Theorem}
\newtheorem{cor}{Corollary}
\newtheorem{lem}{Lemma}

\newtheorem{conj}{Conjecture}

\theoremstyle{definition}

\newtheorem{example}{Example}[section]
\newtheorem{prob}[equation]{Problem}

\newenvironment{rem}{%
\bigskip
\noindent \textsl{{\sl Remark. }}}{\bigskip}
\newenvironment{rems}{%
\bigskip
\noindent \textsl{{\sl Remarks. }}}{\bigskip}

\newcounter {own}
\def\theown {\thesection       .\arabic{own}}

\newenvironment{pf}[1][]{%
 \vskip 3mm
 \noindent
 \ifthenelse{\equal{#1}{}}%
  {{\slshape Proof. }}%
  {{\slshape #1.} }%
 }%
{\qed\bigskip}

\newcommand{\IR}{{\mathbb R}}
\newcommand{\ID}{{\mathbb D}}

\newcommand{\IC}{{\mathbb C}}
\newcommand{\K}{{\mathcal K}}

\newcommand{\D}{{\mathbb D}}

\def\be{\begin{equation}}
\def\ee{\end{equation}}

\newcommand{\bee}{\begin{enumerate}}
\newcommand{\eee}{\end{enumerate}}

\newcommand{\blem}{\begin{lem}}
\newcommand{\elem}{\end{lem}}
\newcommand{\bthm}{\begin{thm}}
\newcommand{\ethm}{\end{thm}}
\newcommand{\bcor}{\begin{cor}}
\newcommand{\ecor}{\end{cor}}
\newcommand{\beg}{\begin{examp}}
\newcommand{\eeg}{\end{examp}}
\newcommand{\begs}{\begin{examples}}
\newcommand{\eegs}{\end{examples}}
\newcommand{\bdefe}{\begin{defin}}
\newcommand{\edefe}{\end{defin}}
\newcommand{\bprob}{\begin{prob}}
\newcommand{\eprob}{\end{prob}}
\newcommand{\bei}{\begin{itemize}}
\newcommand{\eei}{\end{itemize}}

\newcommand{\bcon}{\begin{conj}}
\newcommand{\econ}{\end{conj}}
\newcommand{\bcons}{\begin{conjs}}
\newcommand{\econs}{\end{conjs}}
\newcommand{\bprop}{\begin{propo}}
\newcommand{\eprop}{\end{propo}}
\newcommand{\br}{\begin{rem}}
\newcommand{\er}{\end{rem}}
\newcommand{\brs}{\begin{rems}}
\newcommand{\ers}{\end{rems}}
\newcommand{\bo}{\begin{obser}}
\newcommand{\eo}{\end{obser}}
\newcommand{\bos}{\begin{obsers}}
\newcommand{\eos}{\end{obsers}}
\newcommand{\bpf}{\begin{pf}}
\newcommand{\epf}{\end{pf}}
\newcommand{\ba}{\begin{array}}
\newcommand{\ea}{\end{array}}
\newcommand{\beq}{\begin{eqnarray}}
\newcommand{\beqq}{\begin{eqnarray*}}
\newcommand{\eeq}{\end{eqnarray}}
\newcommand{\eeqq}{\end{eqnarray*}}

\begin{document}
\bibliographystyle{amsplain}
\title{Minimal surfaces associated with stable harmonic convex mappings}
\author{Bappaditya Bhowmik${}^{~\mathbf{*}}$}
\address{Bappaditya Bhowmik, Department of Mathematics,
Indian Institute of Technology Kharagpur, Kharagpur - 721302, India.}
\email{bappaditya@maths.iitkgp.ac.in}
\author{Santana Majee}
\address{Santana Majee, 
International Center for Theoretical Sciences (ICTS-TIFR),  Bengaluru - 560089, India.}
\email{santanamajee@gmail.com}
\subjclass[2020]{30C55, 31A05, 53A10}
\keywords{Minimal graphs, Area-minimizing surfaces, Stable harmonic convex mappings, Convolution, Shear construction.
	\newline
	${}^{\mathbf{*}}$ Corresponding author}
\date{ \today}

\begin{abstract}
We prove that if a minimal surface $X$ is represented as a graph over the range of a stable harmonic convex mapping, then the minimal surfaces generated from $X$ by means of a certain convolution operation are graphs over convex domains, and therefore, are globally area-minimizing. We also derive that all associated minimal surfaces of a minimal graph over the range of stable harmonic convex mappings are globally area-minimizing. Furthermore, we generate examples of stable harmonic convex mappings and associated globally area-minimizing surfaces.
\end{abstract}


\maketitle
\pagestyle{myheadings}
\markboth{B. Bhowmik and S. Majee}{Minimal surfaces associated with stable harmonic convex mappings}

\bigskip
\section{Introduction}
Let $\IC$ be the whole complex plane. We denote by 
$\ID$, $\overline{\ID}$ and $\partial{\ID}$ the open unit disc, the closed unit disc, and the unit circle in $\IC$, respectively. Throughout this article, we call $\Omega$ a simply connected domain in $\IC$ .
A surface $X$ is called a minimal surface if, for every sufficiently small simple closed curve $C$ on $X$, the portion of $X$ bounded by $C$ has the least area among all surfaces spanning $C$. Equivalently, minimal surfaces are characterized by having zero mean curvature at every point. A non-parametric minimal surface is referred to as a minimal graph. While minimal surfaces may possess self-intersections, minimal graphs are known to be embedded, that is, free from self-intersections.
A surface of finite area is said to be globally area-minimizing if it has the smallest area among all surfaces sharing the same boundary. In contrast, a surface of infinite area is considered globally area-minimizing if each of its compact subsurfaces minimizes area (see \cite[Definition 2.1]{DHL}). Throughout this article by area-minimizing surfaces we mean globally area-minimizing surfaces.
Every area-minimizing surface is necessarily a minimal surface; however, the converse does not always hold. For instance, the catenoid is a classical example of a minimal surface that fails to be area-minimizing, although small pieces of it minimize area (see \cite{HL}). In fact, proving that a specific surface is area-minimizing can be challenging. Nonetheless, the following classical result provides some insight (see \cite[p. 67]{FM}).

\begin{manualtheorem}{A}\label{thmB}	
A minimal graph over a convex domain is area-minimizing.
\end{manualtheorem}
In \cite{DHL}, Dorff et. al. established some conditions under which a minimal graph over a certain type of non-convex domain can be area-minimizing. For more information about area-minimizing minimal graphs over non-convex domains, we refer to the articles \cite{DHL,HL}. For some additional information and recent developments on minimal surfaces, we refer to the articles \cite{BM5,DR,KM}.
 
Let $\mathcal{K}$ denote the class of all convex analytic univalent functions $\varphi$ in $\ID$ with the normalizations $\varphi(0)=0$ and $\varphi'(0)=1$. In order to describe the aim of this article, we define the convolution (or, Hadamard product) of two analytic functions. If $\varphi$ and $\psi$ are two analytic functions in $\ID$ with Taylor series expansions of the form
$$
\varphi(z)=\sum_{n=1}^{\infty}a_nz^n, ~ \psi(z)=\sum_{n=1}^{\infty}b_nz^n,~ z\in \ID, 
$$
then the convolution of these two functions is defined by 
$$
(\varphi*\psi)(z):=\sum_{n=1}^{\infty}a_nb_nz^n,~ z\in \ID.
$$

We further need to define the notion of stable harmonic mappings which was introduced and studied by Hern\'{a}ndez and Mart\'{i}n in \cite{RHMM}. A sense-preserving harmonic mapping $f=h+\overline{g}$ (where, $h, g$ are analytic functions) is called stable harmonic convex if each mapping in the family $f_{\lambda}=h+\lambda\overline{g}$, $\lambda\in \partial{\ID}$ is convex. In \cite{RHMM}, it was proved that a sense-preserving harmonic mapping $f=h+\overline{g}$ is stable harmonic convex  in $\ID$ if and only if the corresponding analytic functions $F_{\lambda}=h+\lambda g$ are convex in $\ID$ for all $\lambda\in \partial{\ID}$.

In this article, we consider minimal surfaces which can be represented as graphs over the range of stable harmonic convex mappings. In Theorem~\ref{thm3}, we prove that if $X$ is a minimal graph over the image of a stable harmonic convex mapping $f=h+\overline{g}$ in $\ID$ having Weierstrass representation of the form (\ref{eq1}) (see Theorem~\ref{thmA}), then the minimal surface $Y$ obtained from $X$ by replacing $p$ and $q$ in (\ref{eq1}) with $\widetilde{p}$ and $\widetilde{q}$, respectively, is an area-minimizing minimal graph, where
$$
\widetilde{p}(z)=p(z)*\frac{h(z)}{z}~ {\rm and}~ \widetilde{q}(z)=\sqrt{\frac{ pq^2(z)*g(z)/z}{p(z)*h(z)/z}},~ z\in\ID.
$$
In Theorem~\ref{thm1}, we establish that if $X$ is a minimal surface as above and $Y$ is the minimal surface obtained from $X$ by replacing $p$ and $q$ in (\ref{eq1}) with $\widetilde{p}$ and $\widetilde{q}$, respectively, where
$$
\widetilde{p}(z)=p(z)*\frac{\varphi(z)}{z}~ {\rm and}~ \widetilde{q}(z)=\sqrt{\frac{ \alpha pq^2(z)*\varphi(z)/z}{p(z)*\varphi(z)/z}},~ z\in\ID,
$$
for some $\varphi\in \K$ and $|\alpha|\leq1$, then $Y$ is again an area-minimizing minimal graph. We mention here that, in Theorem~\ref{thm3}, we will get one particular area minimizing minimal surface $Y$ from the given minimal surface $X$; whereas in 
Theorem~\ref{thm1}, by varying $\varphi$ over $\mathcal{K}$, and $\alpha$ over $\overline{\ID}$ we will get a family of area minimizing minimal surfaces from the given minimal surface $X$.

Let us recall that if $X(x,y)$ and $Y(x,y)$ represent isothermal parametrizations of minimal surfaces, then $X$ and $Y$ are called \emph{conjugate minimal surfaces} when their component functions are pairwise harmonic conjugates (i.e. $X_x=Y_y$ and $X_y=-Y_x$). A classic example of such surface is given by helicoid and catenoid, which are known to be conjugate to each other. Furthermore, the one-parameter family of minimal surfaces defined by $Z=(\cos \theta) X+(\sin \theta) Y$, where $\theta\in \IR$, is referred to as the family of \emph{associated minimal surfaces} to the surface $X$.
In \cite{MD}, M. Dorff studied minimal surfaces obtained from a minimal graph over convex domains using certain convolution operation. In the same article, it was proved that all associated surfaces of a minimal graph over a convex domain  are minimal graphs over close-to-convex domains. Our next observation can be considered as an extension of the above result. To be precise, as a direct consequence of Theorem~\ref{thm1}, we deduce that if a minimal surface is expressed as a graph over the range of a stable harmonic convex mapping, then all its associated minimal surfaces are area-minimizing graphs. We prove this result in Corollary~\ref{cor1}.

Additionally, we present a systematic method for constructing stable harmonic convex mappings with dilatation of the form $\omega=\mu z^2$, $\mu\in \ID$, so that the obtained harmonic mappings admit lifts to minimal graphs by the Weierstrass–Enneper representation (see Theorem~\ref{thmC}). This is the content of Theorem~\ref{thm2}. Employing this technique, we construct explicit examples of stable harmonic convex mappings and with the help of these examples, we derive corresponding examples of area-minimizing surfaces using Theorem~\ref{thm1}.

\section{Preliminaries}\label{sec-2}
 Let $\mathcal{H}_0$ be the class of all harmonic mappings $f=h+\overline{g}$ with the normalizations $h(0)=0=g(0)$, $h'(0)=1$ and $g'(0)=0$, where both $h$ and $g$ are analytic in $\ID$.  By $\mathcal{S}_{\mathcal{H}}^0$, we denote the class of all sense-preserving univalent harmonic mappings $f=h+\overline{g}\in \mathcal{H}_0$. Let us denote the class of all stable harmonic convex mappings $f=h+\overline{g}\in \mathcal{H}_0$ by $\mathcal{SHC}$. We recall the definition of convolution of harmonic mappings which will be used in our upcoming discussion. If $f_1,f_2\in \mathcal{H}_0$ have the following Taylor series expansions 
\begin{align}
f_1(z)=&h_1(z)+\overline{g_1(z)}=z+\sum_{n=2}^{\infty}a_{n}z^n+\sum_{n=2}^{\infty}\overline{b_{n}z^n},~ {\rm and}\nonumber\\
f_2(z)=&h_2(z)+\overline{g_2(z)}=z+\sum_{n=2}^{\infty}c_{n}z^n+\sum_{n=2}^{\infty}\overline{d_{n}z^n}\nonumber
\end{align}
in $\ID$, then the harmonic convolution of $f_1$ and $f_2$ is denoted by $f_1*f_2$ and is defined as follows 
$$
(f_1*f_2)(z):=h_1(z)*h_2(z)+\overline{g_1(z)*g_2(z)}=z+\sum_{n=2}^{\infty}a_{n}c_{n}z^n+\sum_{n=2}^{\infty}\overline{b_{n}d_{n}z^n},~\, z\in \ID.
$$ 

In \cite[Theorem 2]{BM}, it was proved that if $\varphi\in \mathcal{K}$, and $f\in \mathcal{S}_{\mathcal{H}}^0$ is a stable harmonic convex mapping, then $(\varphi+\alpha\overline{\varphi})*f$
is a stable harmonic convex mapping for $|\alpha|\leq 1$. With slight modification, we state and outline proof of this result without assuming $f\in \mathcal{S}_{\mathcal{H}}^0$ in the following lemma. 
\blem\label{lem1}
Let $\varphi\in \mathcal{K}$ and $f\in\mathcal{SHC}$. Then $(\varphi+\overline{\alpha \varphi})*f\in\mathcal{SHC}$ for all $|\alpha|\leq 1$.
\elem
\bpf
Since $f=h+\overline{g}\in\mathcal{SHC}$, it follows from \cite[Corollary 3.2]{RHMM} that $f_{\lambda}=h+\lambda g \in \mathcal{K}$ for all $\lambda\in \overline{\ID}$. Therefore the functions
$\varphi*f_{\lambda}=(\varphi*h)+(\lambda \varphi*g) \in \mathcal{K}$ for all $\lambda\in \overline{\ID}$. This implies the functions $F_{\mu}=(\varphi*h)+\mu(\alpha\varphi*g)\in \mathcal{K}$ for $|\alpha|\leq 1$ and for all $\mu\in \overline{\ID}$. Since $f$ is sense-preserving, we get
$$
|(\alpha\varphi*g)'(0)|=0<1=|(\varphi*h)'(0)|.
$$
Therefore by \cite[Lemma 5.15]{CSS}, $(\varphi+\overline{\alpha\varphi})*f$ is a close-to-convex univalent mapping and hence, sense-preserving in $\ID$. Thus, by \cite[Theorem 3.1]{RHMM}, we conclude that $(\varphi+\overline{\alpha\varphi})*f\in\mathcal{SHC}$. This completes the proof.
\epf

In our exploration, the following representation formula for minimal surfaces due to  Weierstrass  (see \cite[p. 168]{PD})  will serve as a powerful and essential tool. 
\begin{manualtheorem}{B}\label{thmA}
Every regular minimal surface $X:\ID\rightarrow \IR^3$ has locally an isothermal parametric representation of the form	
\be\label{eq1}
X=\left({\rm Re}\left\{\int_0^z p(1+q^2)\,dw\right\},\,{\rm Im}\left\{\int_0^z p(1-q^2)\,dw\right\},\,{\rm Im}\left\{\int_0^z 2pq\,dw\right\}\right),
\ee
where $p$ is an analytic function and $q$ a meromorphic function in $\ID$ such that $p$ has a zero of order at least $2m$ whenever $q$ has a pole of order $m$. Conversely, each such pair of functions $p$ and $q$ analytic and meromorphic, respectively, in $\ID$ generates through {\rm(\ref{eq1})} an isothermal parametric representation of a regular minimal surface.
\end{manualtheorem}

Harmonic functions are closely connected with minimal surfaces because the coordinate functions of a minimal surface, when parametrized by isothermal coordinates, are harmonic. 
The following Weierstrass-Enneper representation theorem establishes relationship with minimal surfaces expressed in isothermal parameters and univalent harmonic mappings.  We recall this theorem below (see \cite[p. 177-178]{PD}).
\begin{manualtheorem}{C}\label{thmC}
If a minimal graph $\{(u,v,F(u,v)): u+iv \in\Omega\}$ is parametrized by sense-preserving isothermal parameters $z=x+iy\in \ID$, the projection onto its base plane defines a univalent harmonic mapping $w=u+iv=f(z)$ of $\ID$ onto $\Omega$ whose dilatation is the square of an analytic function. Conversely, if $f=h+\overline{g}$ is a sense-preserving univalent harmonic mapping of $\ID$ onto some domain $\Omega$ with dilatation $\omega= q^2$ for some function $q$ analytic in $\ID$, then the formulas
$$
u= {\rm Re}\,(f(z)),~\, v={\rm Im}\,(f(z)),~\, t=2\,{\rm Im}\,\left(\int_{0}^{z}q(\zeta)h'(\zeta)\,d\zeta\right),
$$
define {\rm(}by isothermal parameters{\rm)} a minimal graph whose projection is $f$. Except for the choice of sign and an arbitrary additive constant in the third coordinate function, this is the only such surface.
\end{manualtheorem}

We need Theorem~\ref{thmC} for proving Theorem~\ref{thm3} and Theorem~\ref{thm1}. For the sake of readers, we briefly explain here the connection between Theorems~\ref{thmA} and \ref{thmC}. Let $X=\{(u,v,F(u,v)): u+iv \in\Omega\}$ be a minimal graph that is parametrized by sense-preserving isothermal parameters in $\ID$ and suppose $X$ has Weierstrass representation of the form {\rm(\ref{eq1})}. If $f$ is the projection map of $X$ onto its base plane, then $f=u+iv$ is a harmonic univalent mapping in $\ID$. We also note that if $f=h+\overline{g}$ in $\ID$, then by Theorem~\ref{thmC} we get $h'=p~ {\rm and}~ g'=pq^2$.

\section{Main Results}\label{sec-3}
In \cite[Theorem 7]{LP}, Li and Ponnusamy proved that if $f\in \mathcal{SHC}$, then the harmonic convolution of $f$ with itself is also a $\mathcal{SHC}$ mapping. 
Utilizing this result and using Theorems~\ref{thmA} and \ref{thmC}, we prove the following result.

\bthm\label{thm3}
Let $f=h+\overline{g}\in\mathcal{SHC}$ and $X=(u,v,t):\ID\rightarrow \IR^3$ be a minimal graph over $f(\D)$ with the Weierstrass representation of the form {\rm(\ref{eq1})}. Let
$$
\widetilde{\omega}(z)=\frac{ p(z)q^2(z)*g(z)/z}{p(z)*h(z)/z},~ z\in\ID
$$
be the square of an analytic function. Then for $\widetilde{p}(z)=p(z)*h(z)/z$  and $\widetilde{q}(z)=\sqrt{\widetilde{\omega}(z)}$, the minimal surface
\be\label{eq2}
Y=\left({\rm Re}\left\{\int_0^z \widetilde{p}(1+\widetilde{q}^2)\,dw\right\},\,{\rm Im}\left\{\int_0^z \widetilde{p}(1-\widetilde{q}^2)\,dw\right\},\,{\rm Im}\left\{\int_0^z 2\,\widetilde{p}\,\widetilde{q}\,dw\right\}\right),
\ee
is a graph over a convex domain, hence, embedded and is area-minimizing.
\ethm

\bpf
It follows from the definition of $\widetilde{p}$ and $\widetilde{q}$ that both are analytic in $\ID$. Hence, it follows from Theorem~\ref{thmA} that $Y$ defines an isothermal parametric representation of a minimal surface. From the hypothesis we see that the projection of the surface $X$ onto the $uv$-plane is $f(\D)$, where $f=h+\overline{g}\in\mathcal{SHC}$. Thus, $f$ can be expressed as 
\begin{align}
	f(z)=&{\rm Re}\,\{h(z)+g(z)\}+i\,{\rm Im}\,\{h(z)-g(z)\}\nonumber\\
	=&{\rm Re}\,\left\{\int_0^z p(\zeta)(1+q^2(\zeta))\,d\zeta\right\}+i\,{\rm Im}\,\left\{\int_0^z p(\zeta)(1-q^2(\zeta)\,d\zeta\right\}\nonumber.
\end{align}
By \cite[Theorem 7]{LP}, it follows that the harmonic mapping $F:=f*f\in\mathcal{SHC}$, and hence, $F$ is univalent and convex in $\ID$. Moreover,  we see that
\beqq
F=H+\overline{G}&=&(h+\overline{g})*(h+\overline{g})\\
&=&(h*h)+(\overline{g*g})\\
&=&{\rm Re}\,\{(h*h)+(g*g)\}+i{\rm Im}\,\{(h*h)-(g*g)\}.
\eeqq
Therefore, from the hypothesis it follows that the dilatation $F$ is
$$
\frac{G'(z)}{H'(z)}=\frac{(g(z)*g(z))'}{(h(z)*h(z))'}=\frac{g'(z)*g(z)/z}{h'(z)*h(z)/z}=\frac{ p(z)q^2(z)*g(z)/z}{p(z)*h(z)/z}=\widetilde{q}^2(z).
$$
As $\sqrt{\widetilde{\omega}}=\widetilde{q}$, and $\widetilde{\omega}$ is the square of an analytic function, the dilatation of $F$ is a square of an analytic function. Hence, by Theorem~\ref{thmC} it follows that $F$ can be lifted to a minimal graph $Y$, where  
\begin{align}
	Y &= \biggl({\rm Re}\,\{(h(z)*h(z))+(g(z)*g(z))\},{\rm Im}\,\{(h(z)*h(z))-(g(z)*g(z))\}, \nonumber \\
	& \qquad  {\rm Im}\left\{\int_0^z 2\sqrt{\left(h(\zeta)*h(\zeta)\right)'\left( g(\zeta)*g(\zeta)\right)'}\,d\zeta\right\}\biggr)\nonumber\\
	&= \biggl({\rm Re}\left\{\int_0^z\left(\left(h'(\zeta)*\frac{h(\zeta)}{\zeta}\right)+\left(g'(\zeta)*\frac{g(\zeta)}{\zeta}\right)\right)\,d\zeta\right\}, \nonumber \\
	& \qquad  {\rm Im}\left\{\int_0^z\left(\left(h'(\zeta)*\frac{h(\zeta)}{\zeta}\right)-\left(g'(\zeta)*\frac{g(\zeta)}{\zeta}\right)\right)\,d\zeta\right\}, \nonumber \\
	& \qquad  2\,{\rm Im}\left\{\int_0^z \left(h'(\zeta)*\frac{h(\zeta)}{\zeta}\right)\sqrt{({g'(\zeta)*{g(\zeta)}/{\zeta}})/({h'(\zeta)*{h(\zeta)}/{\zeta}})}\,d\zeta\right\}\biggr) \nonumber\\
   &= \biggl({\rm Re}\left\{\int_0^z\left(\left(p(\zeta)*\frac{h(\zeta)}{\zeta}\right)+\left(p(\zeta)q^2(\zeta)*\frac{g(\zeta)}{\zeta}\right)\right)\,d\zeta\right\}, \notag \\
	& \qquad  {\rm Im}\left\{\int_0^z\left(\left(p(\zeta)*\frac{h(\zeta)}{\zeta}\right)-\left(p(\zeta)q^2(\zeta)*\frac{g(\zeta)}{\zeta}\right)\right)\,d\zeta\right\}, \notag \\
	& \qquad  2\,{\rm Im}\left\{\int_0^z \left(p(\zeta)*\frac{h(\zeta)}{\zeta}\right)\sqrt{({ (p(\zeta)q^2(\zeta)*{g(\zeta)}/{\zeta}})/({p(\zeta)*{h(\zeta)}/{\zeta}})}\,d\zeta\right\}\biggr)  \notag\\[1mm]
	&= \biggl({\rm Re}\left\{\int_0^z \widetilde{p}(\zeta)(1+\widetilde{q}^2(\zeta))\,d\zeta\right\},\,{\rm Im}\left\{\int_0^z \widetilde{p}(\zeta)(1-\widetilde{q}^2(\zeta))\,d\zeta\right\},\notag \\
	& \qquad \,{\rm Im}\left\{\int_0^z 2\widetilde{p}(\zeta)\,\widetilde{q}(\zeta)\,d\zeta\right\}\biggr)\nonumber.
\end{align}
The convexity of the range of the function $F$ together with Theorem~\ref{thmB} ensure that the surface $Y$ is area-minimizing.
\epf

With the help of Lemma~\ref{lem1} and using Theorems~\ref{thmA} and \ref{thmC}, we prove the following result.

\bthm\label{thm1}
Let $f\in\mathcal{SHC}$ and $X=(u,v,t):\ID\rightarrow \IR^3$ be a minimal graph over $f(\D)$ with the Weierstrass representation of the form {\rm(\ref{eq1})}. Let
$$
\widetilde{\omega}(z)=\frac{\alpha p(z)q^2(z)*\varphi(z)/z}{p(z)*\varphi(z)/z},~z\in\ID,
$$
be the square of an analytic function, where $\varphi\in \mathcal{K}$ and $|\alpha|\leq1$. Then for $\widetilde{p}(z)=p(z)*\varphi(z)/z$ and $\widetilde{q}(z)=\sqrt{\widetilde{\omega}(z)}$, the minimal surface
$$
Y=\left({\rm Re}\left\{\int_0^z \widetilde{p}(1+\widetilde{q}^2)\,dw\right\},\,{\rm Im}\left\{\int_0^z \widetilde{p}(1-\widetilde{q}^2)\,dw\right\},\,{\rm Im}\left\{\int_0^z 2\,\widetilde{p}\,\widetilde{q}\,dw\right\}\right),
$$
is a graph over a convex domain, hence embedded and is area-minimizing.
\ethm

\bpf
It is clear from the definition of $\widetilde{p}$ and $\widetilde{q}$ that both are analytic in $\ID$. Hence, by Theorem~\ref{thmA} it follows that (\ref{eq2}) defines an isothermal parametric representation of a minimal surface. From the hypothesis of the theorem, we see that the projection of the surface $X$ onto the $uv$-plane is $f(\D)$, where $f\in\mathcal{SHC}$. Suppose $f=h+\overline{g}$. Therefore we get
\beqq
f(z)&=&{\rm Re}\,\left\{\int_0^z p(\zeta)(1+q^2(\zeta)\,)\,d\zeta\right\}+i\,{\rm Im}\,\left\{\int_0^z p(\zeta)(1-q^2(\zeta))\,d\zeta\right\}\\
&=&{\rm Re}\,\{h(z)+g(z)\}+i\,{\rm Im}\,\{h(z)-g(z)\}.
\eeqq
Since $f=h+\overline{g}\in\mathcal{SHC}$ and $\varphi\in \mathcal{K}$, by Lemma~\ref{lem1} we conclude that  $F:=(\varphi+\overline{\alpha \varphi})*f\in\mathcal{SHC}$, $|\alpha|\leq 1$. Thus,
\beqq
F=H+\overline{G}&=&(\varphi+\overline{\alpha \varphi})*(h+\overline{g})\\
&=&\varphi*h+\overline{\alpha \varphi*g}\\
&=& {\rm Re}\,\{\varphi*(h+\alpha g)\}+i{\rm Im}\,\{\varphi*(h-\alpha g)\}.
\eeqq
As $F\in\mathcal{SHC}$, it is fully convex (see \cite[Corollary 4.1]{RHMM}) and hence, univalent and convex in $\ID$. Therefore, from the hypothesis the dilatation $F$ can be computed as
$$
\frac{G'(z)}{H'(z)}=\frac{(\alpha g(z)*\varphi(z))'}{(h(z)*\varphi(z))'}=\frac{\alpha g'(z)*\varphi(z)/z}{h'(z)*\varphi(z)/z}=\frac{\alpha p(z)q^2(z)*\varphi(z)/z}{p(z)*\varphi(z)/z}=
\widetilde{q}^2(z).
$$
As $\sqrt{\widetilde{\omega}}=\widetilde{q}$, and $\widetilde{\omega}$ is the square of an analytic function, the dilatation of $F$ is a square of an analytic function. Hence, it follows from Theorem~\ref{thmC} that $F$ can be lifted to a minimal graph $Y$, where
\begin{align}
Y &= \biggl({\rm Re}\,\{\varphi(z)*(h(z)+\alpha g(z))\},\,{\rm Im}\,\{\varphi(z)*(h(z)-\alpha g(z))\}, \notag \\
& \qquad {\rm Im}\left\{\int_0^z 2\sqrt{\left(h(\zeta)*\varphi(\zeta)\right)'\left(\alpha g(\zeta)*\varphi(\zeta)\right)'}\,d\zeta\right\}\biggr)\nonumber\\[1mm]
&= \biggl({\rm Re}\left\{\int_0^z{\varphi(\zeta)}/{\zeta}*(h(\zeta)+\alpha g(\zeta))'\,d\zeta\right\},\,{\rm Im}\left\{\int_0^z{\varphi(\zeta)}/{\zeta}*(h(\zeta)-\alpha g(\zeta))'\,d\zeta\right\}, \notag \\
& \qquad  2\,{\rm Im}\left\{\int_0^z \left(h'(\zeta)*{\varphi(\zeta)}/{\zeta}\right)\sqrt{({
\alpha g'(\zeta)*{\varphi(\zeta)}/{\zeta}})/({h'(\zeta)*{\varphi(\zeta)}/{\zeta}}})\,d\zeta\right\}\biggr)  \notag\\[1mm]
&= \biggl({\rm Re}\left\{\int_0^z \widetilde{p}(\zeta)(1+\widetilde{q}^2(\zeta))\,d\zeta\right\},\,{\rm Im}\left\{\int_0^z \widetilde{p}(\zeta)(1-\widetilde{q}^2(\zeta))\,d\zeta\right\},\notag \\
& \qquad   \,{\rm Im}\left\{\int_0^z 2\,\widetilde{p}(\zeta)\,\widetilde{q}(\zeta)\,d\zeta\right\}\biggr)\nonumber.
\end{align}
The convexity of the range of the function $F=(\varphi+\overline{\alpha \varphi})*f$ together with Theorem~\ref{thmB} imply that the surface $Y$ is area-minimizing.
\epf

As a consequence of Theorem~\ref{thm1} we derive the following corollary.

\bcor\label{cor1}
If $X$ is a minimal graph over the range of a $\mathcal{SHC}$ mapping, then all of its associated minimal surfaces are over convex domains and hence are area-minimizing.
\ecor

\bpf
Suppose $X$ is a minimal graph over $f(\ID)$ with Weierstrass representation in the form (\ref{eq1}), where $f=h+\overline{g}\in \mathcal{SHC}$. Then the associated minimal surfaces of $X$ can be expressed in the following form
$$
X_\theta=\left({\rm Re}\left\{\int_0^z p_\theta(1+q^2)\,dw\right\},\,{\rm Im}\left\{\int_0^z p_\theta(1-q^2)\,dw\right\},\,{\rm Im}\left\{\int_0^z 2p_\theta q\,dw\right\}\right),
$$
where $p_\theta=e^{-i\theta}p$, $0\leq \theta<2\pi$. Moreover by \cite[Corollary 3.4]{MD}, $X_\theta$ will be a minimal graph over the domain $f_\theta(\ID)$, where
$$
f_\theta=e^{-i\theta}h+\overline{e^{-i\theta}g}=e^{-i\theta}(h+e^{2i\theta}\overline{g}),~\, 0\leq \theta<2\pi.
$$
Since $f$ is stable harmonic convex, $h+e^{2i\theta}\overline{g}$ is convex for all $0\leq \theta<2\pi$. Therefore $f_\theta$ is convex for all $0\leq \theta<2\pi$. Thus, 
$X_\theta$ is a minimal graph over a convex domain for all $0\leq \theta<2\pi$, and hence all the associated minimal surfaces of $X$ are area-minimizing.
\epf

Goursat (see \cite[p. 115-116]{DHKW}) demonstrated a method to construct a one-parameter family of minimal surfaces from a given minimal surface and its conjugate. Let $X=(u,v,t)$ be a given minimal surface and $X^*=(u^*,v^*,t^*)$ be its conjugate minimal surfaces. Then for $s\in \IR\setminus\{0\}$, the Goursat transformation $Z=(\xi,\eta,\zeta)$ is a one-parameter family of minimal surfaces, where
\begin{align}
\xi&=\frac{1+s^2}{2s}u+\frac{1-s^2}{2s}v^*,\nonumber\\
\eta&=\frac{1+s^2}{2s}v+\frac{s^2-1}{2s}u^*,\nonumber\\
\zeta&=t\nonumber.
\end{align}
The following corollary arises as a consequence of Theorem~\ref{thm1}.
\bcor\label{cor2}
Let $X=(u,v,t)$ be a minimal graph over the range of a  $\mathcal{SHC}$ mapping. Then for $s\geq 1$, the corresponding Goursat transformation is a graph over convex domain, and hence, area-minimizing.
\ecor
\bpf
Let $X=(u,v,t)$ have the Weierstrass representation in the form (\ref{eq1}), and suppose the projection of $X$ onto the $uv$-plane is the harmonic mapping $f=h+\overline{g}\in \mathcal{SHC}$. It is evident from Theorem~\ref{thm1} that the minimal surface
$$
Y=\left({\rm Re}\left\{\int_0^z \widetilde{p}(1+\widetilde{q}^2)\,dw\right\},\,{\rm Im}\left\{\int_0^z \widetilde{p}(1-\widetilde{q}^2)\,dw\right\},\,{\rm Im}\left\{\int_0^z 2\,\widetilde{p}\,\widetilde{q}\,dw\right\}\right)
$$
is a graph over a convex domain for $\varphi\in \mathcal{K}$ and $|\alpha|\leq1$, where 
$$
\widetilde{p}(z)=p(z)*\frac{\varphi(z)}{z}~\, {\rm and}~\, \widetilde{q}(z)=\sqrt{\widetilde{\omega}(z)}=\sqrt{\frac{\alpha p(z)q^2(z)*\varphi(z)/z}{p(z)*\varphi(z)/z}},~z\in\ID.
$$
In particular, if we choose $\varphi(z)=z/(1-z)$, we see that
$\widetilde{p}=p$ and $\widetilde{q}=\sqrt{\alpha}q$
and consequently, we obtain
\begin{align}
 Y=&\left({\rm Re}\left\{\int_0^z p(\zeta)(1+\alpha q^2(\zeta))\,d\zeta\right\},\,{\rm Im}\left\{\int_0^z p(\zeta)(1-\alpha q^2(\zeta))\,d\zeta\right\},\right.\notag \\
 & \qquad \qquad \qquad \qquad \qquad \left.{\rm Im}\left\{\int_0^z 2\sqrt{\alpha}\,p(\zeta)q(\zeta)\,d\zeta\right\}\right)\nonumber\\
 =&\left({\rm Re}\,\{(h(z)+\alpha g(z))\},\,{\rm Im}\,\{(h(z)-\alpha g(z))\},\,{\rm Im}\left\{\sqrt{\alpha}\int_0^z 2\,\sqrt{h'(\zeta)g'(\zeta)}\,d\zeta\right\}\right)\nonumber.
\end{align}
It is easy to verify that, the surface $X$ and its conjugate surface $X^*$ can be written in the following form
\begin{align}
X=&({\rm Re}\,(h+g),{\rm Im}\,(h-g),t),~{\rm and}\nonumber\\
X^*=&({\rm Im}\,(h+g),-{\rm Re}\,(h-g),t^*),\nonumber	
\end{align}
respectively. Therefore the corresponding Goursat transformation will take the form
$$
Z=\left({\rm Re}\,\left(sh+\frac{g}{s}\right),{\rm Im}\,\left(sh-\frac{g}{s}\right),t\right),~s\geq1.
$$
It is easy to check that if we take $\alpha=1/s^2\in \IR$, then $Z=(1/\sqrt{\alpha}) Y$. Hence, proof of the corollary is complete.
\epf

In \cite{RHMM}, Hern\'{a}ndez and Mart\'{i}n introduced a method to construct examples of stable harmonic convex mappings with non-constant dilatation using the method of shearing. Following similar approach, we construct stable harmonic convex mappings whose dilatation is $\omega=\mu z^2$ with $\mu\in \ID$, and such mappings admit lifts to minimal graphs.

\bthm\label{thm2}
Let $k>0$ and $\psi\in \mathcal{K}$ satisfies the condition
\be\label{eq3}
{\rm Re}\,\left(1+\frac{z\psi''(z)}{\psi'(z)}\right)\geq k.
\ee
Then for sufficiently small values of $|\mu|\in(0,1)$, $\mu\in \ID$, the horizontal shear of $\psi$ with dilatation $\omega=\mu z^2$ is stable harmonic convex.
\ethm 
\bpf
In order to accomplish proof of the theorem, we have to show that if there exist analytic functions $h$ and $g$ defined in $\ID$ that satisfy the conditions $h(z)-g(z)=\psi(z)$ and $\omega(z):=g'(z)/h'(z)=\mu z^2$ with $|\mu|<1$, $z\in \ID$, then the harmonic mapping $f=h+\overline{g}$ is a stable harmonic convex mapping. To prove this, it is sufficient to show that the analytic functions $\psi_\lambda=h-\lambda g$ are convex for all $\lambda\in \partial{\ID}$ (see \cite[Theorem 3.1]{RHMM}). Clearly, $\psi_\lambda$ can be expressed as $\psi_\lambda=h-\lambda g=(h-g)+(1-\lambda)g=\psi+(1-\lambda)g$. We now compute 
\begin{align}
	{\rm Re}\,
	\left(1+\frac{z\psi_\lambda''(z)}{\psi_\lambda'(z)}\right)
	&={\rm Re}\,
	\left(1+z\frac{\psi''(z)+(1-\lambda)g''(z)}{\psi'(z)+(1-\lambda)g'(z)}\right)\nonumber\\	
	&={\rm Re}\,\left(1+\frac{z\psi''(z)}{\psi'(z)}\right)+{\rm Re}\,\left(\frac{z(1-\lambda)(g''(z)h'(z)-g'(z)h''(z))}{(h'(z))^2((1-\lambda \omega(z))(1-\omega(z))}\right)\nonumber\\
	&\geq k+{\rm Re}\,\left(\frac{z(1-\lambda)\omega'(z)}{(1-\lambda \mu z^2)(1-\mu z^2)}\right)\nonumber\\
	&=k+{\rm Re}\,\left(\frac{z(1-\lambda)2\mu z}{(1-\lambda \mu z^2)(1-\mu z^2)}\right)\nonumber\\
	&\geq k-\frac{4|\mu|}{(1-|\mu|)^2}>0,~ \nonumber	
\end{align}
for sufficiently small values of $|\mu|\in(0,1)$, $z\in \ID$. Hence, proof of the theorem is complete.
\epf

Using Theorem~\ref{thm2}, we provide examples of stable harmonic convex mappings that can be lifted to minimal graphs. Subsequently, by applying Theorem~\ref{thm1}, we construct examples of area-minimizing minimal surfaces.

\begin{figure}[ht]
	\subcaptionbox*{(a)  $\theta=0$}{%
		\includegraphics[width=1.8in,height=1.8in]{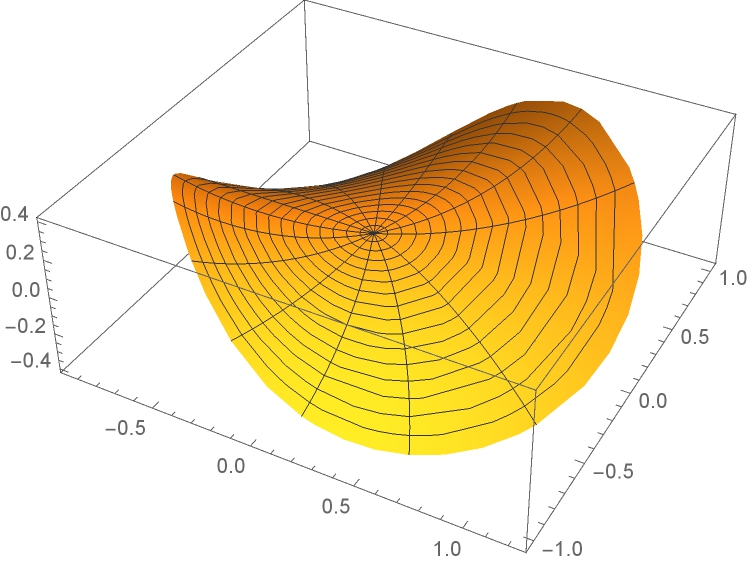}%
	}%
	\hfill
	\subcaptionbox*{(b) $\theta=\pi/4$}{%
		\includegraphics[width=1.8in,height=1.8in]{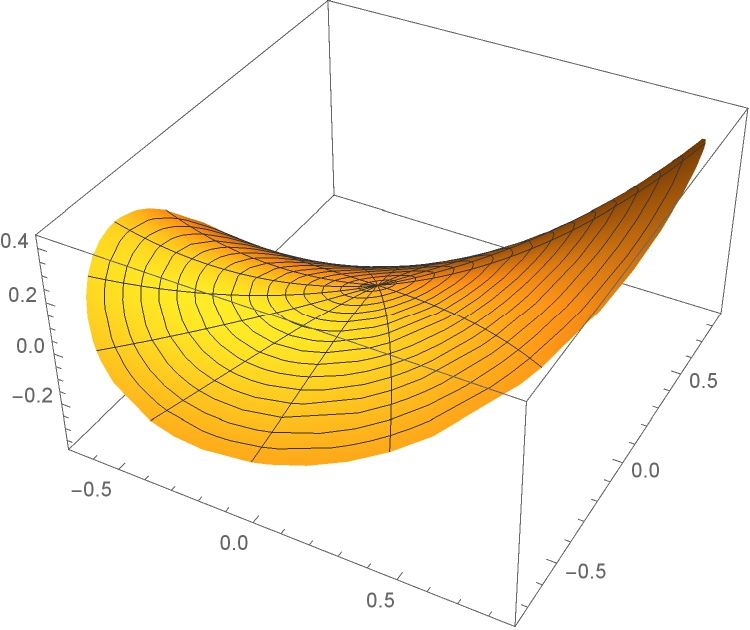}%
	}
	\hfill
	\subcaptionbox*{(c)  $\theta=\pi/2$}{%
		\includegraphics[width=1.8in,height=1.8in]{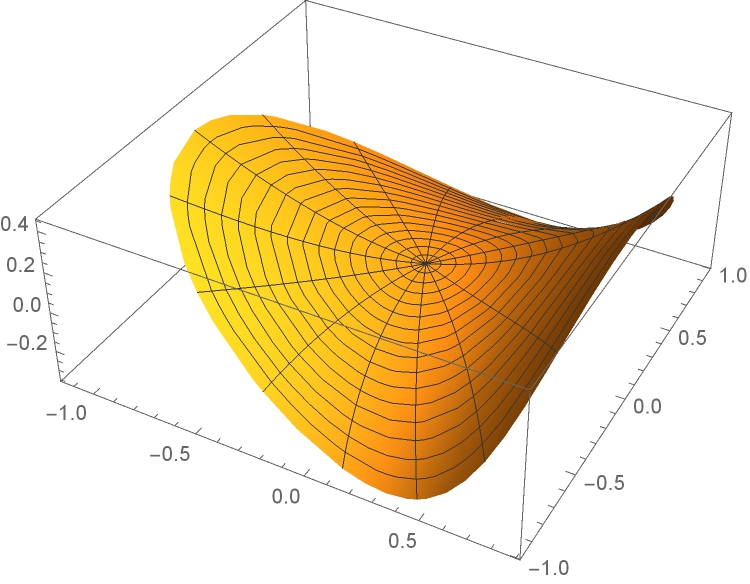}%
	}
	\caption{The surface $X$ ($\theta=0$) and its associated surfaces (upto rotation of the $\widetilde{u}\widetilde{v}$-plane) for $\theta=\pi/4,~\pi/2$ with $\psi(z)=z+z^2/8$}
	\label{f4}
\end{figure}

\begin{example}
In Theorem~\ref{thm2}, let us  take $\psi(z)=h(z)-g(z)=z+z^2/8$. Therefore $\psi$ satisfies the inequality (\ref{eq3}) for $k=2/3$. For the dilatation $\omega=\mu z^2$ we need to determine  $\mu\in \ID$ that satisfies $1-4|\mu|/(1-|\mu|)^2>0$. This condition leads to the inequality $|\mu|^2-8|\mu|+1>0$. Therefore, taking  $\mu=1/8$ we get
$$
h(z)-g(z)=z+\frac{z^2}{8}~ {\rm and}~ g'(z)/h'(z)=\frac{z^2}{8}.
$$
Solving these equations, we obtain
\begin{align}
h(z)=&\sqrt{2}\log\left(
\frac{\sqrt{8}+z}{\sqrt{8}-z}\right)-\log\left(1-\frac{z^2}{8}\right),\nonumber\\
g(z)=&\sqrt{2}\log\left(
\frac{\sqrt{8}+z}{\sqrt{8}-z}\right)-\log\left(1-\frac{z^2}{8}\right)-z-\frac{z^2}{8}\nonumber.
\end{align}
Therefore by Theorem~\ref{thm2}, it follows that
$$
f(z)=h(z)+\overline{g(z)}=\sqrt{8}\log\left|\frac{\sqrt{8}+z}{\sqrt{8}-z}\right|-2\log\left|1-\frac{z^2}{8}\right|-\overline{ \left(z+\frac{z^2}{8}\right)}\in \mathcal{SHC}.
$$	
In this case, we have 
$$
p(z)=h'(z)=\frac{2(z+4)}{8-z^2} ~ {\rm and}~ q(z)=\frac{z}{\sqrt{8}}.
$$
Therefore the minimal surface $X=(u,v,t)$ over $f(\ID)$ is expressed as
\begin{align}
u&={\rm Re}\,\left\{2\sqrt{2}\log\left(
	\frac{\sqrt{8}+z}{\sqrt{8}-z}\right)-2\log\left(1-\frac{z^2}{8}\right)- \left(z+\frac{z^2}{8}\right)\right\},\nonumber\\
v&={\rm Im}\,\left\{z+\frac{z^2}{8}\right\},\nonumber\\
	t&={\rm Im}\,\left\{2\log\left(
	\frac{\sqrt{8}+z}{\sqrt{8}-z}\right)-2\sqrt{2}\log\left(1-\frac{z^2}{8}\right)-\sqrt{2}z\right\}\nonumber.	
\end{align}
Next we obtain area-minimizing surfaces derived from $X$ via convolution with two different $\varphi\in \K$. First by taking $\varphi(z)=z+z^3/9\in \K$, we see that
$$
\widetilde{p}(z)=p(z)*\frac{\varphi(z)}{z}=1+\frac{z^2}{72},~  \widetilde{q}(z)=\sqrt{\frac{\alpha p(z)q^2(z)*\varphi(z)/z}{p(z)*\varphi(z)/z}}=\frac{\sqrt{\alpha} z}{\sqrt{z^2+72}},~ |\alpha|\leq1.
$$
Here both $\widetilde{p}$ and $\widetilde{q}$ are analytic in $\ID$. Hence by Theorem~\ref{thm1}, we obtain the area-minimizing minimal surface $Y_1$ defined by
$$
Y_1=\left({\rm Re}\,\left(z+\frac{1+\alpha}{216}z^3\right),\,{\rm Im}\,\left(z+\frac{1-\alpha}{216}z^3\right),\,{\rm Im}\,\left(\frac{\sqrt{\alpha}}{108}\big((z^2+72)^{3/2}-432\sqrt{2}\big)\right)\right).
$$
The image of the surface $Y_1$ for $\alpha=0.9$ is described in Figure~\ref{f2} (a). Next, if we take $\varphi(z)=z/(1-z)\in \mathcal{K}$, we obtain 
$$
\widetilde{p}(z)=p(z)*\frac{\varphi(z)}{z}=\frac{2(z+4)}{8-z^2},~  \widetilde{q}(z)=\sqrt{\frac{\alpha p(z)q^2(z)*\varphi(z)/z}{p(z)*\varphi(z)/z}}=\frac{\sqrt{\alpha} z}{\sqrt{8}},~ |\alpha|\leq1.
$$
\begin{figure}[ht]
	\subcaptionbox*{(a) Image of $Y_1$ for $\alpha=0.9$}{%
		\includegraphics[width=2.5in,height=2.5in]{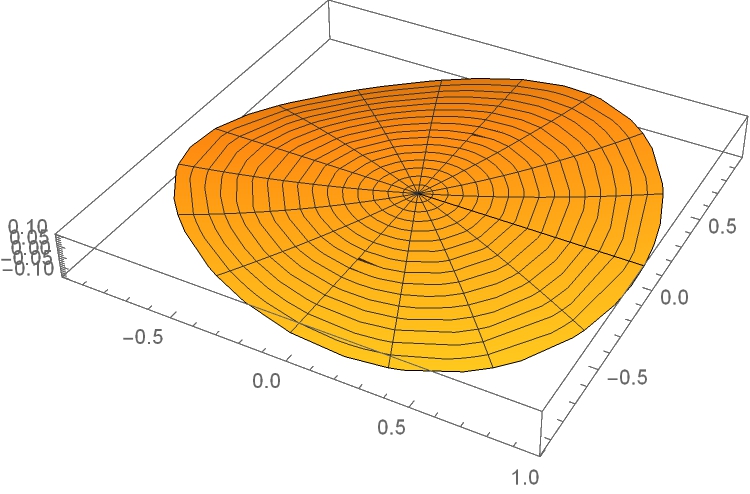}%
	}%
	\hfill
	\subcaptionbox*{(b) Image of $Y_2$ for $\alpha=0.7$}{%
		\includegraphics[width=2.5in,height=2.5in]{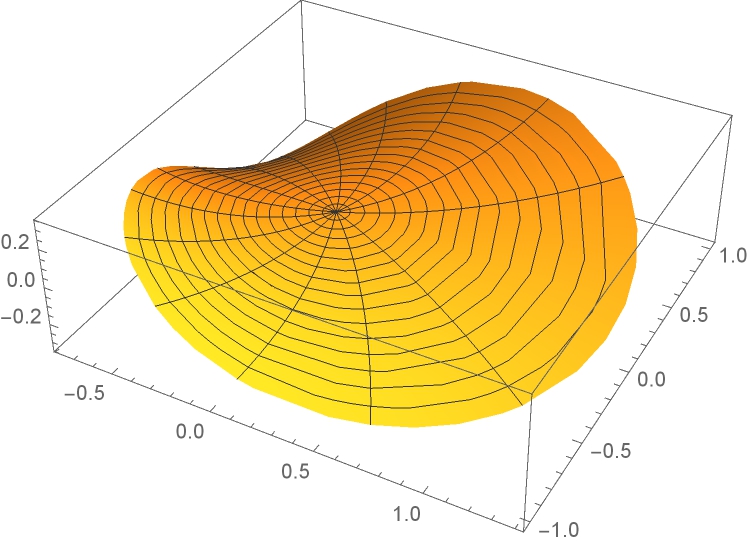}%
	}
	\caption{Minimal surfaces corresponding to the horizontal shear of $\psi(z)=z+z^2/8$ via convolution with different $\varphi\in \K$}
	\label{f2}
\end{figure}
Therefore by Theorem~\ref{thm1}, the minimal surface $Y_2=(\widetilde{u},\widetilde{v},\widetilde{t})$ will be area-minimizing, where
\begin{align}
	\widetilde{u}&={\rm Re}\,\left\{(1+\alpha)\left(\sqrt{2}\log\left(
	\frac{\sqrt{8}+z}{\sqrt{8}-z}\right)-\log\left(1-\frac{z^2}{8}\right)\right)-\alpha \left(z+\frac{z^2}{8}\right)\right\},\nonumber\\
	\widetilde{v}&={\rm Im}\,\left\{(1-\alpha)\left(\sqrt{2}\log\left(
	\frac{\sqrt{8}+z}{\sqrt{8}-z}\right)-\log\left(1-\frac{z^2}{8}\right)\right)+\alpha \left(z+\frac{z^2}{8}\right)\right\},\nonumber\\
	\widetilde{t}&={\rm Im}\,\left\{\sqrt{\alpha}\left(2\log\left(
	\frac{\sqrt{8}+z}{\sqrt{8}-z}\right)-2\sqrt{2}\log\left(1-\frac{z^2}{8}\right)-\sqrt{2}z\right)\right\}\nonumber.	
\end{align}
The image of the surface $Y_2$ for $\alpha=0.7$ is described in Figure~\ref{f2} (b). In particular, if we take $|\alpha|=1$, then $\widetilde{q}(z)=e^{i\theta}z/\sqrt{8}$ for some $\theta\in \IR$. In this case, the surface $Y_2$ will generate all the associated surfaces of $X$ up to a rotation of the $\widetilde{u}\widetilde{v}$-plane. The images of $X$ and its associated surfaces are described in Figure~\ref{f4}.

\end{example}
\vspace{.01cm}

\vspace{.01cm}

\noindent{\bf Acknowledgements}: The authors of this article would like to thank ANRF, India for its financial support through Core Research Grant (Ref.No.-  CRG/2022/001835).

\end{document}